\documentclass[12pt]{amsart}
\usepackage[utf8]{inputenc}
\usepackage{amsmath}
\usepackage{amsfonts}
\usepackage{amssymb}
\usepackage{amsthm}
\usepackage[dvipsnames]{xcolor}
\usepackage{tikz}
\usepackage{todonotes}
\usepackage{graphicx}
\usepackage{subcaption}
\usepackage{hyperref}
\usepackage[capitalise]{cleveref}

\newtheorem{theorem}{Theorem}

\newtheorem{exemple}[theorem]{Example}
\newtheorem{lemma}[theorem]{Lemma}
\newtheorem{proposition}[theorem]{Proposition}
\newtheorem{corollary}[theorem]{Corollary}

\newcommand{\bwt}{\mathrm{bw}}
\newcommand{\sbw}{\mathrm{bws}}
\newcommand{\alphabet}{\mathrm{Alph}}

\pagecolor{white}   
\color{black} 

\begin{document}
	
	\title[]{Standard factorization of clustering words}
	\author[M.~Dugas]{Myles Dugas}
	\address[M.~Dugas]{Département de mathématiques et statistique, Université de Moncton}
	\email{end5995@umoncton.ca}
	\author[M.~Lapointe]{Mélodie Lapointe}
	\thanks{This work was supported by the Natural Sciences and Engineering Research Council of Canada (NSERC), [RGPIN-2024-05920]}
	\address[M.~Lapointe]{Département d'informatique et de mathématique, Université du Québec à Chicoutimi}
	\email{melodie\_lapointe@uqac.ca}

	
	
	\date{\today}
	\begin{abstract}
		Clustering words generalize Christoffel words over a larger alphabet through a characterization of Christoffel words based on their Burrows-Wheeler transform. 
		In this paper, we prove that every clustering Lyndon word admits a unique factorization as a product of two clustering Lyndon words, extending the classical standard factorization of Christoffel word. Furthermore, we use this factorization to construct a forest of infinite binary trees labelled by clustering Lyndon words similar to the Christoffel tree.
	\end{abstract}
	
	\maketitle
	
	\section{Introduction}
	
	The Burrows-Wheeler transform of a word $w$ is obtained by first listing the conjugates of $w$ in lexicographical 
	order and then concatenating the last letters of the conjugates in this order. A primitive word $w$ is clustering
	 if its image under the Burrows-Wheeler transform regroups all occurrences of each letter together.
	  For example, the word $aluminium$ is clustering, since $\bwt(aluminium) = mmnauuiil$. 
	
	In 2003, Mantaci, Restivo and Sciortino showed that Christoffel words and their conjugates are the only clustering 
	words on a binary alphabet~\cite{MRS2003}.
	This result motivates the study of clustering words as an extension of Christoffel words
	 over larger alphabets.
	 Several papers have identified properties shared by Christoffel words and clustering 
	 words in various contexts, such as interval exchange transformations~\cite{FZ2013,DH2025,FZ2026},
	  rich words~\cite{RR2009,RR2011} and band bricks over some gentle algebra~\cite{DLPPRT2025}.  
	 Due to the importance of Christoffel words, clustering words are one extension among 
	 many others in the literature, such as epichristoffel words\cite{P2009},
	 Arnoux-Rauzy words~\cite{GJ2009} and finite episturmian words~\cite{GJ2009}.

	The close connection between clustering words and Christoffel words naturally leads us to explore whether other properties
	of Christoffel words are also shared by clustering words. In this article, we first extend the standard factorization of 
	the Christoffel word to the clustering word and then use it to construct an infinite forest labelled by clustering words similar
	to the Tree of Christoffel words.

	The standard factorization of a Christoffel word $w$ is $w = uv$ where $u$ and $v$ are both Christoffel words. Moreover,
	this factorization is unique~\cite{BL1993}. 
	That is, any Christoffel word is a Lyndon word, and the standard factorization of a Christoffel word coincides with its right
	and left standard factorization~\cite{M1999}.

	In this paper, we prove that a clustering Lyndon word also has a unique factorization $uv$ such that $u$ and $v$ are both 
	clustering Lyndon words. This factorization also coincides with the right
	 standard factorization of Lyndon words. However, in general, the left standard 
	 factorization is not equal to the right standard factorization for a clustering Lyndon word.

	The tools used to show the existence and the unicity of the standard factorization of
	 Christoffel words are based on their geometric definition~\cite{BdL1997,R2019}. Clustering Lyndon words
	 does  not have a geometric definition. Instead, we use links between the Burrows-wheeler transform and the standard
	factorization of Lyndon words to obtain our main result.

   	This article is structured as follows. Section 2 recalls many definitions and properties used in the paper. 
	In section 3, we present properties of the Burrows-Wheeler transform of factors of 
	a Lyndon word. In section 4, we prove our main result on the unique factorization of clustering Lyndon words. 
	In section 5, we present a construction similar to the Tree of Christoffel words for clustering words.   
	
	\section{Clustering words}

	\subsection{Words}
	
	Let $A = \{a_1,\dots, a_r\}$ be a totally ordered alphabet, where $a_1 < a_2 < \dots < a_r$. A word $w$ on the free monoid $A^*$ is a sequence of letters, i.e., $w = w_1 \dots w_n$.
	The length of $w = w_1\dots w_n$, denoted by $|w|$, is $n$.
	
	A word $w$ is called {\em primitive} if it is not the power of another word, that is, if there exists a word $z$ such that $w = z^n$, then $n = 1$.
	The \emph{conjugates} of a word $w$ of length $n$ are the words $w_i \dots w_n w_1 \dots w_{i-1}$.
	If a word $w$ is primitive, then it has exactly $n$ distinct conjugates.
	
	 A word $u$ is a {\em factor} of $w$ if there exist two words $x,y \in A^*$ such that $w = xuy$. 
	Similarly, $u$ is a {\em prefix } of $w$ if $x = \varepsilon$ and $u$ is a {\em suffix } of $w$ if $y = \varepsilon$.
	A factor, a prefix or a suffix $u$ of a word $w$ is called {\em proper} if $u \neq w$.
	A {\em subword}  $s$ of the word $w$ is a word in which all the letters in $s$ appear in the same order in $w$. 
	The key difference between a factor and a subword of $w$ is that all the letters of a factor must appear 
	consecutively in $w$.
	\begin{exemple}\label{ex:subword}
		The word $abac$ is both a factor and a subword of the word $abacac$.
		The word $bc$ is a subword of $abacac$, but it is not a factor.
		The word $cb$ is neither a factor nor a subword of $abacac$, since no occurrence of the letter $c$ ever precedes an occurrence of the letter $b$. 
	\end{exemple}

	The lexicographic order is an extension of the total order on $A$ defined by the following: if $u,v \in A^*$, we have $u < v$ if either $u$ is a proper prefix of $v$, or $u = rxs$ and $v = ryt$ such that $x < y$ and $x,y \in A$ and $r,s,t \in A^*$.

	\subsection{Clustering words}
	To define clustering words, we first need to introduce the {\em Burrows-Wheeler transform} of a word.
	Let $w$ be a primitive word of length $n$ on a totally ordered alphabet.
	Let $w_1 < w_2 < \dots < w_n$ be its conjugates, lexicographically ordered.
	Let $l_i$ be the last letter of the word $w_i$ for $1\leq i \leq n$.
	The {\em Burrows-Wheeler transform} of the word $w$, denoted by $\bwt(w)$, is the word $l_1 \dots l_n$.
	For example, the Burrows-Wheeler transform of the word $apartment$ is $\bwt(apartment) =tpmteaanr$ 
	(see Figure~\ref{fig:bwt}).
	One can check that two words $u$ and $v$ are conjugates if and only if $\bwt(u) = \bwt(v)$ (see~\cite{MRS2003}).

	\begin{figure}
		\setcounter{MaxMatrixCols}{20}
		\begin{align*}
			\begin{matrix}
				a & p & a & r & t & m & e & n & \smash{\color{black}\fbox{\color{black}\rule[-115pt]{0pt}{2pt}$t$}}\\
				a & r & t & m & e & n & t & a & p  \\
				e & n & t & a & p & a & r & t & m  \\
				m & e & n & t & a & p & a & r & t  \\
				n & t & a & p & a & r & t & m & e  \\
				p & a & r & t & m & e & n & t & a  \\
				r & t & m & e & n & t & a & p & a  \\
				t & a & p & a & r & t & m & e & n  \\
				t & m & e & n & t & a & p & a & r  \\
			\end{matrix}
		\end{align*}
		\caption{The conjugates of the word $apartment$ sorted in lexicographic order. The last column is its Burrows-Wheeler}
		\label{fig:bwt}
	\end{figure}
	
	A primitive word $w$ is {\em $\pi$-clustering} if $$\bwt(w) = a_{\pi(1)}^{|w|_{a_{\pi(1)}}} \dots a_{\pi(r)}^{|w|_{a_{\pi(r)}}},$$ where $\pi$ is a permutation on $\{1,\dots, r\}$.
	For example, the word $$aluminium = a_1 a_3 a_6 a_4 a_2 a_5 a_2 a_6 a_4$$ is $451623$-clustering, since $\bwt(aluminium) = mmnauuiil$.
	A word is {\em perfectly clustering} if the permutation $\pi$ is the symmetric permutation, i.e., $\pi(i) = r - i + 1$, for all $i \in \{1,\dots,r\}$.
	A well-known family of perfectly clustering words is Christoffel words and their conjugates (see~\cite{MRS2003,R2019}).
	
	Since all conjugates of a primitive word have the same Burrow-Wheeler transform, we choose one word per 
	conjugacy class. In the remainder of this paper, we study only clustering
	Lyndon words.
	
	\subsection{Christoffel words}
	
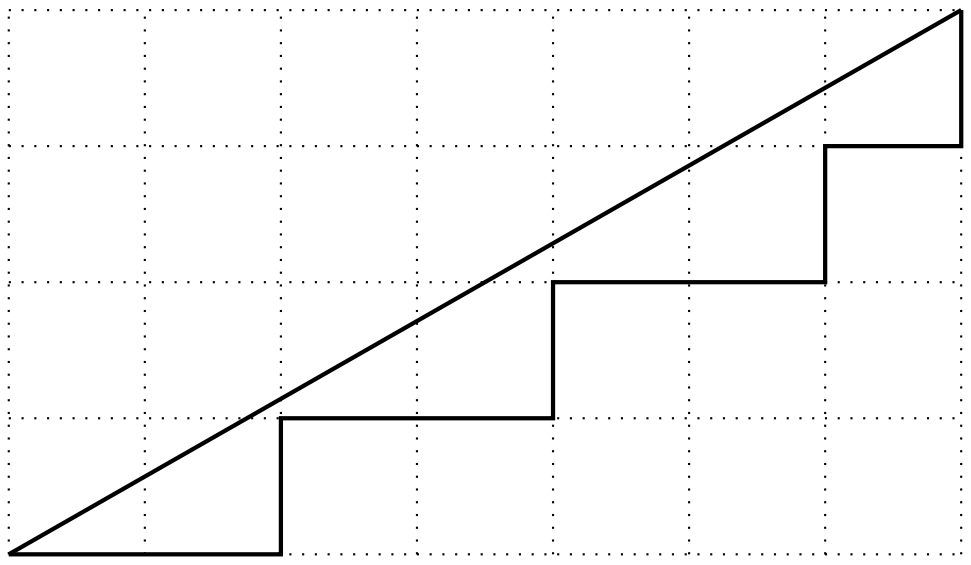
\begin{figure}
		\begin{center}
			\begin{tikzpicture}[scale=0.9]
				\draw[dotted] (0,0) grid (7,4);
				\draw[thick] (0,0) -- (7,4);
				\draw[thick] (0,0) -- (2,0) -- (2,1) -- (4,1) -- (4,2) -- (6,2) -- (6,3) -- (7,3) -- (7,4);
			\end{tikzpicture}
		\end{center}
		\caption{The Christoffel path of slope $4/7$.}
		\label{fig:Christoffel}
	\end{figure}

	Let us recall the classical definition of Christoffel words.
	Let $p$ and $q$ be two relatively prime integers, and $A  = (q,p)$ a point in the discrete plane $\mathbb{Z} \times \mathbb{Z}$.
	The \emph{Christoffel path} of slope $p/q$ is the discrete path, formed by elementary steps right and upward, from the origin $O$ to $A$, lying under the segment $OA$, and such that the polygon is delimited by this segment and the path does not contain any integral point, except those lying on the path (see Figure~\ref{fig:Christoffel}).
	The \emph{Christoffel word} of slope $p/q$ is the word on the free monoid $\{a,b\}^*$, which represents the Christoffel path of slope $p/q$, where $a$ represents a right step and $b$ represents an upward step. 
	For example, the Christoffel word of slope $4/7$ is the word $aabaabaabab$ (see Figure~\ref{fig:Christoffel}).
	Let us recall that Christoffel words are Lyndon 
	words~\cite{BdL1997} and perfectly clustering Lyndon words~\cite{MRS2003}. For a comprehensive overview of Christoffel words, see~\cite{R2019}.
	
	\subsection{Lyndon words}
	A word $w$ is called a \emph{Lyndon word} if it is primitive, and the minimal word in the lexicographic order among
	 its conjugates. 
	In other words, $w$ is a Lyndon word if and only if, for each nontrivial factorization of $w = uv$,
	 one has $w < vu$. 
	 Moreover, $w$ is a Lyndon word if and only if $w<v$ for all proper suffix $v$ of
	  $w$ (see \cite{L1997} for more details). 
	
	The \emph{right standard factorization} of a Lyndon word $w$ is $w=uv$ where $v$ is the longest proper suffix of $w$ which is a Lyndon word.
	In the right standard factorization of a Lyndon word, $u$ and $v$ are both Lyndon words and $u < v$. Moreover, if $u$ and $v$ are both Lyndon words with $u < v$, then $uv$ is also a Lyndon word.
    
	The {\em left standard factorization} of a Lyndon word $w$ is $w = uv$ where $u$ is the longest proper prefix of $w$
	which is a Lyndon word, $u$ and $v$ are both Lyndon words and $u< v$. In general, the left and right standard factorization
	of a word are distinct.
	
	\section{Properties of the right standard factorization of a Lyndon word}
	
	The Burrows-Wheeler transform of the factors in the standard factorization of a Lyndon word are subwords of the 
	Burrows-Wheeler transform of the original Lyndon word. 
	This important observation allows us to prove the existence of a factorization of a clustering Lyndon word into a product 
	of two clustering Lyndon words.  
	
	\begin{lemma}\label{lemme:suffix order}
		For $w$ a Lyndon word, the lexicographic order of the nonempty suffixes of $w$ agrees with the lexicographic
		 order of the conjugates of $w$.
	\end{lemma}
	
	The proof of Lemma~\ref{lemme:suffix order} is similar to \cite[Proposition 2.1]{HR2003}, however, \cite{HR2003} used the 
	infinite lexicographical order instead of the lexicographical order. 
	
	\begin{proof}
		Let $w$ be a Lyndon word. Take $w_1=s_1p_1$ and $w_2=s_2p_2$ to be distinct conjugates of $w$ 
		where $s_1,\ s_2$ are suffixes of $w$ and $p_1,\ p_2$ are prefixes of $w$. 
		It is sufficient to show that $s_1 < s_2 \Leftrightarrow s_1p_1 < s_2p_2$.
		
		Suppose that $s_1 < s_2$.
		If $s_1$ is not a prefix of $s_2$, then $s_1 < s_2 \Rightarrow s_1p_1 < s_2p_2$ as shown in \cite{L1997}.
		If $s_1$ is a prefix of $s_2$, we have $s_2=s_1x$.
		Meaning the order of $s_1p_1$ and $s_2p_2$ is decided between $p_1$ and $xp_2$.
		Decompose $p_1$ in $p_1=yz$ such that $|y|=|x|$. 
		Since $y$ is a prefix of $w$, a Lyndon word, it is smaller than any other factor of $w$ of the same 
		length \cite{L1997}.
		Then, $y<x$ $\Rightarrow s_1y<s_1x \Rightarrow s_1y < s_2 \Rightarrow s_1p_1 < s_2p_2$. 
		
		Suppose that $s_1p_1 < s_2p_2$. 
		If $s_1$ is a prefix of $s_2$, then $s_2=s_1x$. 
		Since $s_1 < s_1x=s_2$ for any word $x$, we have that $s_1<s_2$.
		If $s_1$ is not a prefix of $s_2$, then there is either at least one difference between $s_1$ and $s_2$.
		That is, the order of $s_1p_1$ and $s_2p_2$ is determined by the order of $s_1$ and $s_2$.
		Thus, $s_1 < s_2$. 
	\end{proof}

	\begin{corollary}\label{cor:ordre_suffix}
		Let $w$ be a Lyndon word with right standard factorization $w = uv$. If $p$ is a proper suffix of $w$ and $p \neq v$, then $v < p$.
	\end{corollary}

	\begin{proof}
		This is a direct consequence of Lemma~\ref{lemme:suffix order}.
	\end{proof}
	
	For $w$ a Lyndon word and $x$ a factor of $w$, define $\sbw(w,x)$ to be the subword of $\bwt(w)$ corresponding 
	to the conjugates of $w$ ending with a nonempty prefix of $x$. 
	For example, $\bwt(ababac) = cbbaaa$ and $\sbw(ababac, abac) = cbaa$ which is the subword corresponding 
	to $w_1w_3w_4w_5$.
	In fact, if $u$ and $v$ are the factors in the standard factorization of the word $w$, the subwords given 
	by $\sbw(w,u)$ and $\sbw(w,v)$ are exactly $\bwt(u)$ and $\bwt(v)$. This is not true for all factors of a Lyndon
	 word, for example, $\sbw(ababac,bac) = cba$ and $\bwt(bac) = bca$.
	
	\begin{proposition}~\label{prop:subword}
		Let $w$ be a Lyndon word with right standard factorization $w = uv$. Then, $\sbw(w,u) = \bwt(u)$ and 
		$\sbw(w,v) = \bwt(v)$.
	\end{proposition}
	
	\begin{proof}
		We have $\sbw(w,u)$ the subword of $\bwt(w)$ made up of the last letter of each of the nonempty prefixes of $u$, in the order they appear in $\bwt(w)$.
		The corresponding conjugates of $w$ are of the form $s v p$ with $u = p s$.
		By Lemma \ref{lemme:suffix order}, we only need to show that the order of those conjugates in $\bwt(w)$ is the same as the order of the conjugates $sp$ in $\bwt(u)$.
		
		Since the second word in $\bwt(w)$ is $vu$ and the first word in $\bwt(u)$ is $u$, the first letter in $\sbw(w,u)$ and $\bwt(u)$ are equal.
		Let $w_1=s_1vp_1$ and $w_2=s_2vp_2$ be two distinct conjugates of $w$ with $s_1,s_2$ nonempty suffixes of $u$, and $p_1,p_2$ prefixes of $u$.  
		Without loss of generality, suppose that $w_1 < w_2$. By Lemma \ref{lemme:suffix order}, we have $s_1v < s_2v$.
		If $s_1$ is not a prefix of $s_2$, then  $s_1 <s_2$ and $s_1p_1 < s_2p_2$. 
		If $s_1$ is a prefix of $s_2$, then $s_1 < s_2$ and $s_2$ can be written as $s_1x$.  
		Thus, we compare $x$ a suffix of $u$ with $p_1$ a prefix of $u$. 
		Since $u$ is a Lyndon word, all of its proper prefixes precede its proper suffixes of the same length.
		Thus, $p_1$ is decomposable in $p_1=x'y$ where $|x|=|x'|$ and $x' < x$.
		It follows that $s_1p_1<s_2p_2$.
		Consequently, the order of the nonempty suffixes of $u$ follows the order of the conjugates of $w$ beginning with those suffixes.  
		So, the order of the conjugates of $u$ in $\bwt(u)$ and the order of the conjugates of $w$ in $\bwt(w)$ beginning with a proper nonempty suffix of $u$, corresponds.
		Therefore, $\sbw(w,u) = \bwt(u)$.
		
		Proving that $\sbw(w,v) = \bwt(v)$ is simpler, as we only need to compare conjugates of $w$ of the form $s u p$ 
		with conjugates of $v$ of the form $sp$. In that case, the suffixes of $v$ are also suffixes of $w$. 
		Since $v$ and $w$ are both Lyndon words, the order of their suffixes is the same as the order of the conjugates, beginning with those suffixes 
		by Lemma \ref{lemme:suffix order}. Therefore, $\sbw(w,v) = \bwt(v)$.
	\end{proof}
	
	Proposition \ref{prop:subword} has some consequences for the Burrows-Wheeler transform of the factors in the right 
	standard factorization of a Lyndon word.
	
	\begin{corollary}
		Let $w$ be a Lyndon word with right standard factorization $w = uv$. Then, $\bwt(w)$ can be divided into two complementary subwords giving $\bwt(u)$ and $\bwt(v)$.
	\end{corollary}
	
	\begin{proof}
		This follows immediately from Proposition \ref{prop:subword}.
	\end{proof}
	
	\begin{corollary}\label{cor:existance facto}
		Let $w$ be a clustering Lyndon word with right standard factorization $w = uv$. Then, $u$ and $v$ are both clustering Lyndon words.
	\end{corollary}
	
	\begin{proof}
		By Proposition~\ref{prop:subword}, $\sbw(w,u) = \bwt(u)$ and $\sbw(w,v) = \bwt(v)$ meaning that the order of the letters appearing in $\bwt(u)$ and $\bwt(v)$ is the same as the order of the letters in $\bwt(w)$. Since $w$ is a clustering Lyndon word, then $u$ and $v$ are clustering Lyndon words.
	\end{proof}

	\section{Factorization of clustering Lyndon word}\label{sec:Main}
	
	A key property of Christoffel words is their standard factorization. Namely, a proper Christoffel word can be uniquely written as a product of two Christoffel words~\cite{BL1993}. In this section, we obtain a similar result on clustering Lyndon words on any alphabet.

	The Burrows-Wheeler matrix of a word $w$ is a matrix with rows corresponding to conjugates of $w$ lexicographically ordered, with row elements being the letters of the corresponding conjugate. 
		The last column of the Burrows-Wheeler matrix is $\bwt(w)$. The Burrows-Wheeler matrix of the word $ababac$ is 
		given in Figure  \ref{fig:matrix}.
		
		\begin{figure}
			\begin{align*}
				\begin{matrix}
					a & b & a &b & a & c \\
					a & b & a & c & a & b \\
					a & c & a & b & a & b \\
					b & a & b & a & c & a \\
					b & a & c & a & b & a \\
					c & a & b & a & b & a 
				\end{matrix}
			\end{align*}
			\caption{The Burrows-Wheeler matrix of the word}
			\label{fig:matrix}
		\end{figure}
	
	\begin{theorem}\label{theorem:unicite}
		Each proper clustering Lyndon word can be uniquely written as the product of two clustering Lyndon words.
	\end{theorem}
	
	Remark that the permutation of the factors $u$ and $v$ of $w$ is either the same as $w$ or it is a subword of the permutation of $w$.
	For example, the factorization of the $cba$-clustering Lyndon word $acbbc$ is $ac$ and $bbc$ which are clustering words with the permutations $ca$ and $cb$ respectively.
	\begin{proof}
	Let $w$ be a clustering Lyndon word with right standard factorization $w = uv$.
	By Corollary \ref{cor:existance facto}, $u$ and $v$ are clustering words.
	Let $w=xy$ another factorization of $w$ such that $x \neq u$. Suppose that $x$ and $y$ are both Lyndon words.
	Since $uv$ is the standard factorization of $w$, $v$ is the longest suffix of $w$ being a Lyndon word.
	Then, $|y|<|v|$ and $|x|>|u|$.
	Thus, $x=up_v$ with $p_v$ a proper nonempty prefix of $v$. 
	It is sufficient to show that $x$ is not a clustering Lyndon word. 
	
	There are two cases to consider: whether the last letters of $x$ and $u$ are equal or not. 

	 Suppose that the last letter of $x$ and the last letter of $u$ are different.
		
		\begin{itemize}
			\item If the last letter of $x$ is equal to the last letter of $w$, we have the following:
			
			\[u=p_us, \ x=p_xl, \ w=up_vl\]  
			with $s,l \in \mathcal{A}$ and $p_u,\ p_x, \ p_v$ maximal proper prefixes of $u, \ x$ and $v$, respectively.
			We know the first two lines of the Burrows-Wheeler matrix of $w$ are $up_vl$ and $vp_ux$.
			Further down in the Burrows-Wheeler matrix, there is the conjugate $yx=yp_xl$. This is a contradiction, since $w$ is a clustering word and $x\neq w$. 
			
			\item 	If the last letter of $x$ is not equal to the last letter of $w$, we have the following:
			\[u=p_us, \ x=p_xr, \ w=up_vl\]
			with $s,r,l \in \mathcal{A}$, $s \neq r$ , $r \neq l$ and $p_u,\ p_x, \ p_v$ maximal proper prefixes of $u, \ x$ and $v$ respectively.
			If $l \in \alphabet(x)$, then it does not appear first in $\bwt(x)$.
			Thus, $x$ is not clustering.	
			If $l \notin \alphabet(x)$, then we compare the first few lines of the Burrows-Wheeler matrix of $w$ and $x$.
			The first two lines of the Burrows-Wheeler matrix of $w$ are $up_vl$ and $vp_us$.
			The first line of the Burrows-Wheeler matrix of $x$ is $p_xr$.
			Later, the conjugate $p_vp_us$ appear in the Burrows-Wheeler matrix of $x$.
			Since, $r \neq l$ and $r \neq s$, $x$ is not clustering.
		\end{itemize}
		
		 Suppose that the last letter of $x$ and the last letter of $u$ are equal. 
		We can write $u$, $x$ and $w$ as 
		\[u=p_udk,\ x=p_udkp_vek, \ w=p_udkp_veky \]
		with $d,e,k \in \mathcal{A}$ and $p_u,\ p_x, \ p_v$ proper nonempty prefixes of $u, \ x$ and $v$, respectively.
		We construct part of the Burrows-Wheeler matrix of $w$:
		\begin{center}
					\begin{tabular}{|p{1.8cm}|p{2.7cm}|}
						\hline
						$u$ & $v$ \\
						\hline
					\end{tabular}
					\\
					\begin{tabular}{|p{2.7cm}|p{1.8cm}|}
						\hline
						$v$ & $u$ \\
						\hline
					\end{tabular}
					\\
					\begin{tabular}{c}
						$\vdots$ \\
					\end{tabular}
					\\
					\begin{tabular}{|p{0.2cm}|p{0.6cm}|p{0.2cm}|p{0.2cm}|p{0.5cm}|p{0.7cm}|p{0.2cm}|}
						\hline
						$k$ & $p_v$ & $e$ & $k$ & $y$ & $p_u$ & $d$\\
						\hline
					\end{tabular}
					\\
					\begin{tabular}{c}
						$\vdots$ \\
					\end{tabular}
					\\
					\begin{tabular}{|p{0.2cm}|p{0.5cm}|p{0.7cm}|p{0.2cm}|p{0.2cm}|p{0.6cm}|p{0.2cm}|}
						\hline
						$k$ & $y$ & $p_u$ & $d$ & $k$ & $p_v$ & $e$\\
						\hline
					\end{tabular}
					\\
				\end{center}
		We follow the corresponding conjugates of $kp_vekyp_ud$ and $kyp_udkp_ve$ in the Burrows-Wheeler matrix of $x$.
		These conjugates are of the form $x_1=kp_vekp_ud$ and $x_2 = kp_udkp_ve$. 
		By Lemma \ref{lemme:suffix order}, we know that the order on $x_1$ and $x_2$ is the same as the order on the suffixes $kp_vek$ and $k$.
		Thus $x_2<x_1$. 
		We now construct part of the Burrows-Wheeler matrix of $x$:
		\begin{center}
					\begin{tabular}{|p{2.8cm}|p{0.2cm}|p{0.2cm}|}
						\hline
						$p_x$ & $e$  & $k$\\
						\hline
					\end{tabular}
					\\
					\begin{tabular}{c}
						$\vdots$ \\
					\end{tabular}
					\\
					\begin{tabular}{|p{0.2cm}|p{0.6cm}|p{0.2cm}|p{0.2cm}|p{0.7cm}|p{0.2cm}|}
						\hline
						$k$ & $p_u$ & $d$ & $k$  & $p_v$ & $e$\\
						\hline
					\end{tabular}
					\\
					\begin{tabular}{c}
						$\vdots$ \\
					\end{tabular}
					\\
					\begin{tabular}{|p{0.2cm}|p{0.6cm}|p{0.2cm}|p{0.2cm}|p{0.7cm}|p{0.2cm}|}
						\hline
						$k$ & $p_v$ & $e$ & $k$  & $p_u$ & $d$\\
						\hline
					\end{tabular}
					\\
					\begin{tabular}{c}
						$\vdots$ \\
					\end{tabular}
					\\
				\end{center}

		If $d \neq e$, then $x$ is not clustering.
		If $d = e$, then we continue in this manner by comparing $dkp_vp_ui$ and $eks_vp_xj$, with $i,j \in \mathcal{A}$.
		We repeat this process until either $i \neq j$ ($x$ is not clustering), or we obtain the word $x$.
		In that case, we have shown that $u=k^n$ with $k$ a letter. This is a contradiction, since $u$ is a Lyndon word.
		
		Thus, there is no other factorization of $w$ such that both factors are clustering Lyndon words. 
	
	\end{proof}
	
	Although \cref{theorem:unicite} and \cite[Theorem 1]{BL1993} are stated similarly, they are distinct: they are proved using 
	different arguments and lead to different consequences.
	In fact, Borel and Laubie \cite{BL1993} proved a stronger result: for any proper Christoffel word $w$, the only factorization
	 of $w$ into a product of Lyndon words is the standard factorization, meaning that the right and the
	  left standard factorization of a Christoffel word coincide. 
	For clustering Lyndon word $w$, the right and left factorization of $w$ can be distinct.
	If the right standard factorization and the left standard factorization  of a clustering Lyndon word are not equal, there is at 
	 least a factor in their left factorization, which is not a clustering word.
	For example, the word $acaccacbcacc$ is $cba$-clustering, its right standard factorization is $acacc.acbcacc$ and 
	its left standard factorization is $acaccacbc.acc$ but the word $acaccacbc$ is not clustering, since 
	$\bwt(acaccacbc)$ is $ccccbcaaa$.

	Christoffel-Lyndon words were introduced \cite{MR2013} to study words that have the same left and right standard 
	factorization. Obviously, clustering Lyndon words are not Christoffel Lyndon words in general. However, it is unclear
	if Christoffel-Lyndon words are clustering Lyndon words.

	\section{A forest of clustering Lyndon word}
	
	The standard factorization of a Christoffel word enables a recursive construction of the set of all
	Christoffel words called the Tree of Christoffel words. To construct the Tree of Christoffel words; one labels the root of an infinite 
	binary tree with $ab$; then the children of a Christoffel word $w$ with standard factorization $w=uv$ are $uuv$ 
	and $uvv$. 
	In \cite{BdL1997}, Berstel and de Luca showed that each Christoffel word appears exactly once in the Tree of Christoffel words. 
	Here, we explore the recursive properties of the standard factorization of clustering Lyndon words, leading us to an 
	infinite forest of clustering words. 
	
	\begin{proposition}~\label{prop:down}
		Let $w$ be a clustering Lyndon word with right standard factorization $w =uv$, 
		then the words $u(uv)$ and $(uv)v$ are both clustering Lyndon words with the indicated standard factorization. 
	\end{proposition}

	Before proving Proposition \ref{prop:down}, we need some lemmas about the standard factorization of a Lyndon word.
	A \emph{border} of a word $w$ is a nontrivial proper prefix of $w$, which is also a suffix of $w$.
	A word is said \emph{unbordered} if it has no border. Lyndon words are unbordered (see~\cite{R2019} Corollary 13.2.3).
	\begin{lemma}\label{lemma:suffix of v}
		Let $w$ be a Lyndon word with standard factorization $w=uv$. 
		If $p$ is a proper nonempty prefix of $v$ and $s$ is a proper suffix of $u$ such that $|p| = |s|$, then $s > p$.
	\end{lemma}
	\begin{proof}
		We decompose $w$ as $w = xspy$ with $p$ a proper nonempty prefix of $v$, $s$ a proper nonempty suffix of $u$ such 
		that $|s| = |p|$.
		Arguing by contradiction, assume that $s \leq p$.
		If $s < p$, then $spy < py = v$ since $|p| = |s|$. This is a contradiction with Corollary~\ref{cor:ordre_suffix}.
		If $s = p$, then $sv = pv$. Since $v$ is a Lyndon word, $v < y$. Combining both relations, we obtain
		$ sv = pv < py = v$; $sv < v$ which contradicts Corollary~\ref{cor:ordre_suffix}. Therefore, $s > p$.

		\end{proof}

		\begin{lemma}\label{lemma:uuv:order}
			Let $w$ be a Lyndon word with right standard factorization $w = uv$. In the Burrows-Wheeler matrix of $uuv$, the word $suvp$ is immediately followed by the word $svup$ with $s$ a suffix of $u$ and $p$ a prefix of $u$. 
		\end{lemma}
		
		\begin{proof}
		Let $c_1=suvp$ and $c_2=svup$ be conjugates of $uuv$ where $p$ is a proper prefix 
		of $u$ and $s$ is a proper suffix of $u$.
		Since $u < v$, we have $c_1<c_2$.
		We show that no conjugate $c_3$ of $uuv$ exists such that $c_1<c_3<c_2$. There is
		three cases to consider: $c_3 = yuvx$, $c_3 = yvux$ or $c_3 = yuux$.
		In all three cases, $y$ is not a proper prefix of $s$ or $s$ is not a proper prefix of $s$, otherwise $c_3 < c_1 < c_2$ or $c_1 < c_2 < c_3$.

			Suppose that $c_3$ is a conjugate of $uuv$ of the form $c_3=yuvx$, with $x$ a prefix 
			of $u$ and $y$ a suffix of $u$ such that $p \neq x$ and $s \neq y$. 
			\begin{enumerate}
				\item If $|y|<|s|$ and $y$ is a prefix of $s$, then we compare the remainder suffix of $s$ and a proper prefix of $u$ of the same length.
				Since $u$ is a Lyndon word, its proper prefixes precede its proper suffixes of the same length. 
				Thus, $yuvx < suvp$ and $c_3<c_1 < c_2$.
				
				\begin{center}
					$c_3 \,$\begin{tabular}{|p{0.5cm}|p{1.2cm}|p{0.8cm}|p{1cm}|}
						\hline
						$y$ & $u$ & $v$ & $x$\\
						\hline
					\end{tabular}
					\\
					$c_1\, $\begin{tabular}{|p{1cm}|p{1.2cm}|p{0.8cm}|p{0.5cm}|}
						\hline
						$s$ & $u$ & $v$ & $p$\\
						\hline
					\end{tabular}
					\\
					$c_2\, $\begin{tabular}{|p{1cm}|p{0.8cm}|p{1.2cm}|p{0.5cm}|}
						\hline
						$s$ & $v$ & $u$ & $p$\\
						\hline
					\end{tabular}
				\end{center}
				
				\item If $|y|>|s|$ and
				 $s$ is a prefix of $y$, then we compare a proper suffix of $u$ with a proper prefix of $v$ of the same length. 
				Since $v$ is the longest suffix of $uv$ being a Lyndon word, all of its proper prefixes precede the 
				proper suffixes of $u$ by Lemma~\ref{lemma:suffix of v}. 
				Thus, $c_1 < c_2<c_3$.
				\begin{center}
					$c_3\,$\begin{tabular}{|p{1.25cm}|p{1.2cm}|p{0.8cm}|p{0.25cm}|}
						\hline
						$y$ & $u$ & $v$ & $x$\\
						\hline
					\end{tabular}
					\\
					$c_1\, $\begin{tabular}{|p{1cm}|p{1.2cm}|p{0.8cm}|p{0.5cm}|}
						\hline
						$s$ & $u$ & $v$ & $p$\\
						\hline
					\end{tabular}
					\\
					$c_2\,$\begin{tabular}{|p{1cm}|p{0.8cm}|p{1.2cm}|p{0.5cm}|}
						\hline
						$s$ & $v$ & $u$ & $p$\\
						\hline
					\end{tabular}
					\\
				\end{center}
				 
			\end{enumerate}  
			
			Suppose that $c_3$ is a conjugate of $uuv$ of the form $c_3=yvux$ with $x$ a proper nonempty 
			prefix of $u$ and $y$ a proper nonempty suffix of $u$ such that $x\neq p$ and 
			$y \neq s$.
			
			\begin{enumerate}
				\item If $|y|<|s|$
				and $y$ is a prefix of $s$,then we compare a prefix of $v$ with a suffix of $u$ of the same length. 
				By Lemma~\ref{lemma:suffix of v}, we know that the prefixes of $v$ precede the suffixes of $u$ of the same length. 
				Thus, $c_3<c_1<c_2$.
				\begin{center}
					$c_3\,$\begin{tabular}{|p{0.5cm}|p{0.8cm}|p{1.2cm}|p{1cm}|}
						\hline
						$y$ & $v$ & $u$ & $x$\\
						\hline
					\end{tabular}
					\\
					$c_1\,$\begin{tabular}{|p{1cm}|p{1.2cm}|p{0.8cm}|p{0.5cm}|}
						\hline
						$s$ & $u$ & $v$ & $p$\\
						\hline
					\end{tabular}
					\\
					$c_2\,$\begin{tabular}{|p{1cm}|p{0.8cm}|p{1.2cm}|p{0.5cm}|}
						\hline
						$s$ & $v$ & $u$ & $p$\\
						\hline
					\end{tabular}
				\end{center}

				\item If  $|y|>|s|$ and 
				$s$ is a prefix of $y$, then we compare a proper nonempty suffix of $u$ with a proper nonempty prefix of $v$ of the same length.
				Thus, $c_1 < c_2<c_3$.
				\begin{center}
					$c_3\,$\begin{tabular}{|p{1.25cm}|p{0.8cm}|p{1.2cm}|p{0.25cm}|}
						\hline
						$y$ & $v$ & $u$ & $x$\\
						\hline
					\end{tabular}
					\\
					$c_1 \,$\begin{tabular}{|p{1cm}|p{1.2cm}|p{0.8cm}|p{0.5cm}|}
						\hline
						$s$ & $u$ & $v$ & $p$\\
						\hline
					\end{tabular}
					\\
					$c_2\,$\begin{tabular}{|p{1cm}|p{1cm}|p{1cm}|p{0.5cm}|}
						\hline
						$s$ & $v$ & $u$ & $p$\\
						\hline
					\end{tabular}
					\\
				\end{center}

			\end{enumerate}
			
			Suppose that $c_3$ is a conjugate of $uuv$ of the form $c_3=yuux$, where $x$ is a prefix of $v$ and $y$ is a suffix of $v$.
			
			\begin{enumerate}
				\item If $|y|<|s|$ and
				and $y$ is a prefix of $s$, then we compare a suffix of $u$ with a prefix of $u$ of the same length. 
				Since $u$ is a Lyndon word, all of its prefixes precede the suffixes of the same length.
				Thus, $c_3<c_1<c_2$.
				\begin{center}
					$c_3\, $\begin{tabular}{|p{0.4cm}|p{1.2cm}|p{1.2cm}|p{0.7cm}|}
						\hline
						$y$ & $u$ & $u$ & $x$ \\
						\hline
					\end{tabular}
					\\
					$c_1 \,$\begin{tabular}{|p{1cm}|p{1.2cm}|p{0.8cm}|p{0.5cm}|}
						\hline
						$s$ & $u$ & $v$ & $p$\\
						\hline
					\end{tabular}
					\\
					$c_2\,$\begin{tabular}{|p{1cm}|p{0.8cm}|p{1.2cm}|p{0.5cm}|}
						\hline
						$s$ & $v$ & $u$ & $p$\\
						\hline
					\end{tabular}
				\end{center}

				\item If $|y|=|s|$.
				If $y \neq s$, then $c_3$ either precedes or succeeds both $c_1$ and $c_2$.
				If $y=s$, then we compare $uux$ with $uvp$.
				This is the same as comparing $ux$ and $vp$.
				If $u$ is not a prefix of $v$, then we have $ux<vp$, since $u<v$.
				If $u$ is a prefix of $v$, then we compare a prefix of $v$ with a suffix of $v$. 
				Since $v$ is a Lyndon word, then prefixes of $v$ precede the suffixes of $v$ of the same length.
				This gives us $ux<vp$.
				Thus, $c_3<c_1<c_2$.
				\begin{center}
					$c_3\, $\begin{tabular}{|p{0.8cm}|p{1.2cm}|p{1.2cm}|p{0.3cm}|}
						\hline
						$y$ & $u$ & $u$ & $x$ \\
						\hline
					\end{tabular}
					\\
					$c_1\, $\begin{tabular}{|p{0.8cm}|p{1.2cm}|p{1.2cm}|p{0.3cm}|}
						\hline
						$s$ & $u$ & $v$ & $p$\\
						\hline
					\end{tabular}
					\\
					$c_2\,$\begin{tabular}{|p{0.8cm}|p{1.2cm}|p{1.2cm}|p{0.3cm}|}
						\hline
						$s$ & $v$ & $u$ & $p$\\
						\hline
					\end{tabular}
				\end{center}

				\item If $|y|>|s|$ and 
				$s$ is a prefix of $y$, then we compare a suffix of $v$ with a prefix of $v$ of the same length. 
				Since $v$ is a Lyndon word, its prefixes precede its suffixes of the same length.
				Thus, $c_1 < c_2<c_3$.
				\begin{center}
					$c_3\, $\begin{tabular}{|p{0.9cm}|p{1.2cm}|p{1.2cm}|p{0.2cm}|}
						\hline
						$y$ & $u$ & $u$ & $x$ \\
						\hline
					\end{tabular}
					\\
					$c_1\, $\begin{tabular}{|p{0.8cm}|p{1.2cm}|p{0.8cm}|p{0.7cm}|}
						\hline
						$s$ & $u$ & $v$ & $p$\\
						\hline
					\end{tabular}
					\\
					$c_2\, $\begin{tabular}{|p{0.8cm}|p{0.8cm}|p{1.2cm}|p{0.7cm}|}
						\hline
						$s$ & $v$ & $u$ & $p$\\
						\hline
					\end{tabular}
					\\
				\end{center}
				
			\end{enumerate}
		
		Thus, the word $suvp$ is immediately followed by the word $svup$ in the Burrows-Wheeler matrix of $uuv$.
		\end{proof}

		\begin{lemma}\label{lemma:uvv:order}
			Let $w$ be a Lyndon word with right standard factorization $w = uv$. In the Burrows-Wheeler matrix of $uvv$ the word $suvp$ is immediately followed by the word $svup$ with $s$ a suffix of $v$ and $p$ a prefix of $v$.
		\end{lemma}
		
		\begin{proof}
			The proof of this lemma is analogous to the proof of Lemma \ref{lemma:uuv:order}.
		\end{proof}

		We now have the tools to show Proposition~\ref{prop:down}.
		
		\begin{proof}[Proof of Proposition \ref{prop:down}]
			Let $w$ be a Lyndon clustering word with standard factorization $w=uv$. 
			Since $u < uv$, we have that $uuv$ is a Lyndon word by~\cite{L1997}.
			
			We want to show that $u,uv$ is the standard factorization of $uuv$. Arguing par contradiction,  
			suppose that there is a longer suffix than $uv$ of $uuv$ which is also a Lyndon word. This suffix can be written as $suv$ with $s$ a suffix of $u$. We have that $u < s$ since $u$ is a Lyndon word. Therefore, $uvs < suv$. This is a contradiction. Thus, the standard factorization of $uuv$ is $u,uv$.
			
			Let check that $uuv$ is clustering. Since the standard factorization of $uuv$ is $u, uv$, we have 
			that $\sbw(uuv,uv) = \bwt(uv)$ by Proposition~\ref{prop:subword}. Moreover, $uv$ is a clustering meaning that $\bwt(uv)$ regroups all the occurrences of each letter in $uv$.
			By Lemma \ref{lemma:uuv:order}, every conjugate $suvp$ of $uuv$ is immediately followed by the 
			conjugate $svup$ in the Burrows-Wheeler matrix of $uuv$, where $u=ps$.
			Thus, $\bwt(uuv)$ corresponds to $\sbw(uuv,uv)$ where the letters appearing in $u$ are doubled. 
			Since this does not affect the order of $\bwt(uuv)$, $uuv$ is a clustering Lyndon word.
			
			The proof to show that $uvv$ is a clustering Lyndon word is analogous but we replaced 
			Lemma~\ref{lemma:uuv:order} is replaced by Lemma~\ref{lemma:uvv:order}.
		\end{proof}
		
		
		
		In the case of Christoffel words, Proposition \ref{prop:down} mean that the Tree of Christoffel words 
		is well-defined. In fact, every proper Christoffel word appears exactly once in the Tree of Christoffel words, since in the standard factorization $w=uv$ either $u$ is a prefix of $v$ or $v$ is a suffix of $u$. In the case of clustering Lyndon words, there are infinitely many words $w$ with standard factorization $w = uv$, such that neither $u$ is a prefix of $v$ or $v$ is a suffix a $u$.
		This explains why our construction yields a forest rather than a tree. 
		
\begin{figure}[htbp]
    \centering

    \begin{subfigure}{0.45\textwidth}
        \centering
        \includegraphics[width=\textwidth]{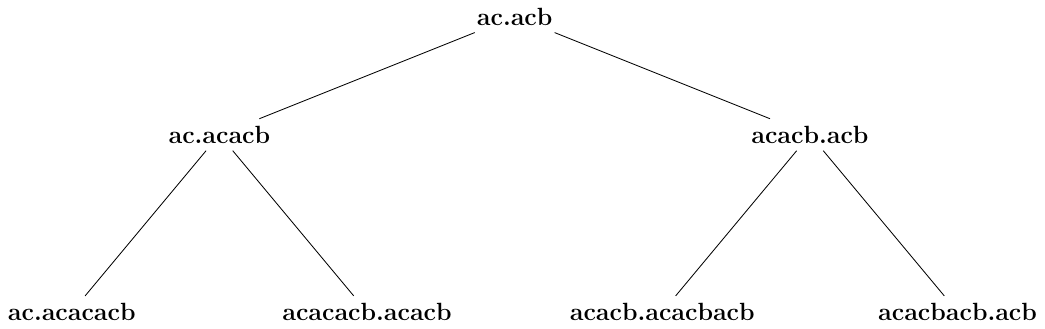}
    \end{subfigure}
    \hfill
    \begin{subfigure}{0.45\textwidth}
        \centering
       \includegraphics[width=\textwidth]{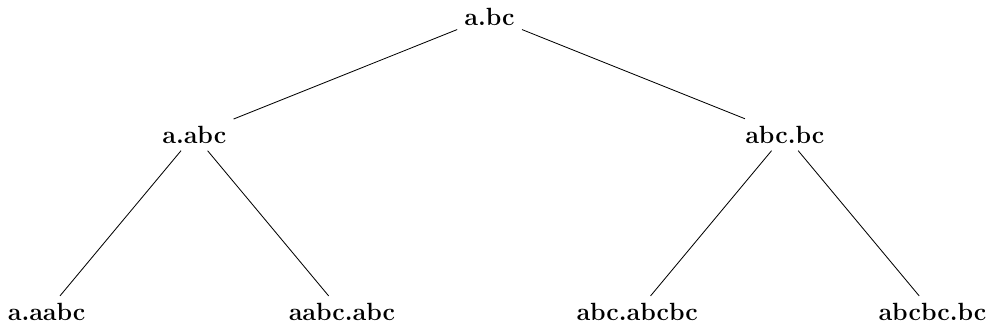}
    \end{subfigure}

    \vspace{0.5cm}

    \begin{subfigure}{1\textwidth}
        \centering
       \includegraphics[width=\textwidth]{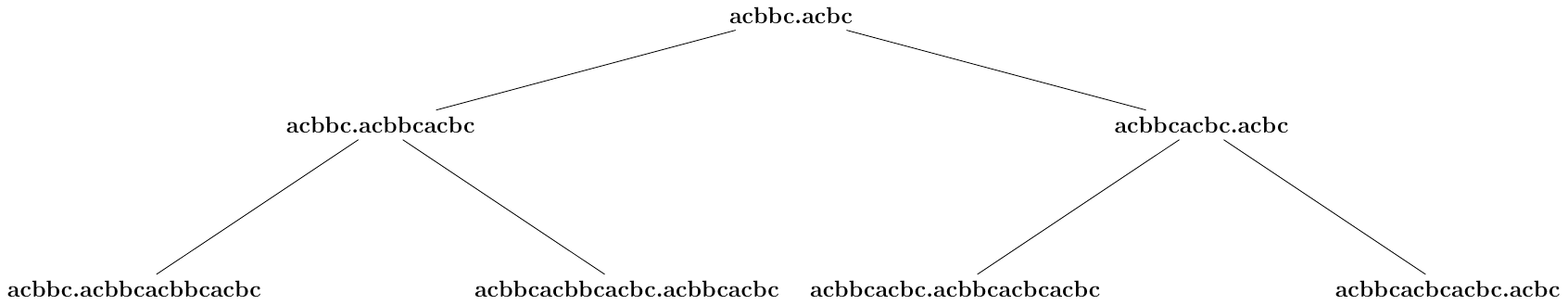}
    \end{subfigure}

    \caption{Some infinite binary tree in the forest of clustering Lyndon words}
	\label{fig:forest}
\end{figure}

		Each clustering
		 Lyndon word $w$ with standard factorization $w = uv$, such that $u$ is not a prefix of $v$ and $v$ is not a suffix of $u$ is the root of an infinite tree of clustering Lyndon words.
		  In Figure \ref{fig:forest}, we show the beginning of the trees with root $acacb$, $abc$ and $acbbcacbc$. At this time, we do not know how to obtain all clustering Lyndon words that appear as a root in the forest. Note that there are infinitely many, since words such as $a.b^nc$ are clustering Lyndon words and the roots of an infinite tree for all positive integers $n$.

\textbf{Acknowledgements.} The authors want to thank Hugh Thomas for the fruitful discussion during our collaboration on a separated project.
	
	\bibliographystyle{splncs04}
	\bibliography{biblio}
	
\end{document}